\documentclass[11pt,a4paper]{article}
\usepackage{amsmath,amssymb,amsthm,mathtools,array}
\usepackage[no-math]{fontspec}

\usepackage[
  left=2.65cm, right=2.45cm, top=2.52cm, bottom=2.28cm,
  headheight=15pt, headsep=.55cm, footskip=.85cm
]{geometry}
\usepackage{setspace}
\usepackage{titlesec}
\titleformat{\section}{\normalfont\Large\bfseries}{\thesection}{.8em}{}
\titleformat{\subsection}{\normalfont\large\bfseries}{\thesubsection}{.75em}{}
\titleformat{\subsubsection}{\normalfont\normalsize\bfseries}{\thesubsubsection}{.7em}{}
\titlespacing*{\section}{0pt}{1.6em}{.8em}
\titlespacing*{\subsection}{0pt}{1.25em}{.55em}
\titlespacing*{\subsubsection}{0pt}{1em}{.4em}

\usepackage{fancyhdr,xcolor,hyperref}
\hypersetup{
  pdftitle={Soria's Conjecture on Differentiation by Rectangular Bases},
  pdfsubject={Soria's conjecture, two-parameter monomial rectangle maximal operators, and weak-type LlogL estimates},
  pdfkeywords={Soria's conjecture; rectangle maximal operators; monomials; LlogL; differentiation theorems},
  bookmarksnumbered=true,bookmarksopen=true,
  colorlinks=true,linkcolor=black,citecolor=black,urlcolor=blue!50!black
}
\numberwithin{equation}{section}
\newtheorem{theorem}{Theorem}[section]
\newtheorem{lemma}[theorem]{Lemma}
\newtheorem{proposition}[theorem]{Proposition}
\newtheorem{corollary}[theorem]{Corollary}
\newtheorem{conjecture}[theorem]{Conjecture}
\newcommand{\R}{\mathbb{R}}
\newcommand{\ind}{\mathbf{1}}
\DeclareMathOperator{\rank}{rank}

\title{\bfseries Soria's Conjecture on Differentiation\\by Rectangular Bases}
\author{Fengyou Sun, Dashan Fan, Junyan Zhao, Jiecheng Chen}
\date{}

\begin{document}
\maketitle
\thispagestyle{empty}

\begin{abstract}
\noindent
This paper presents a unified study of Soria's conjecture on differentiation
for two-parameter monomial rectangle families, treating the four-dimensional
and higher-dimensional cases separately. For any four-dimensional monomial
family with nonnegative exponents, we obtain a weak-type $L\log L$ estimate
for its maximal operator; for general real exponents, the weak-type $L\log L$
estimate holds if and only if the four exponent vectors lie in a common
closed half-plane bounded by a line through the origin. We then extend the
result to arbitrary dimensions and prove that Soria's conjecture holds in
every dimension. Finally, we propose a generalized Soria conjecture.
\end{abstract}



\section{Introduction and Main Results}\label{sec:1}

Zygmund's conjecture on differentiation with respect to rectangle bases is
a fundamental problem in harmonic analysis. For the family of all axis-parallel
rectangles, Jessen, Marcinkiewicz, and Zygmund~\cite{JMZ1935} proved that it
differentiates $L(\log L)^{n-1}$. Zygmund~\cite{Zygmund1967} (Theorems 1 and 2)
proved that differentiation holds for $L(\log L)^{k-1}$ functions if the
side lengths take at most $k$ distinct values, or if the sides are divided
into $k$ groups, with the side lengths in each group being increasing
functions of an independent parameter for that group and tending continuously
to zero at zero. When the same side depends on several parameters, what
geometric condition determines the logarithmic power?

C\'ordoba and R. Fefferman~\cite{CordobaFefferman1975,CordobaFefferman1977} studied maximal estimates and
differentiation of integrals using rectangle coverings and overlap
multiplicities. For three-dimensional rectangles $(s,t,\varphi(s,t))$,
C\'ordoba~\cite{Cordoba1979} obtained a weak-type $L\log L$ result when $\varphi$
is nondecreasing in each variable. If an additional side $\psi(s,t)$,
nondecreasing in each variable, is adjoined, Soria~\cite{Soria1986} (Proposition 6)
constructed an example requiring at least two logarithms. On page 7 of the
same paper, he proposed the study of monomial rectangles
$(s^{a_1}t^{b_1},\ldots,s^{a_n}t^{b_n})$, where every $a_i,b_i,s,t>0$,
and in particular mentioned the following monomial rectangle family:
\begin{equation}\label{eq:1.1}
  \left(s,t,(st)^{1/2},(st^2)^{1/3}\right),\qquad s,t>0.
\end{equation}

R. Fefferman and Pipher~\cite{FeffermanPipher2005} pointed out the higher-dimensional
difficulty in the integral-separation step of the three-dimensional proof.
Chen and Zhang~\cite{ChenZhang2008} (Proposition 3.1) proved a weak-type $L\log L$
estimate for $(\varphi_1(s),\ldots,\varphi_u(s),\psi_1(t),\ldots,\psi_v(t),
\Phi(s,t))$ when each function is increasing in its corresponding variable,
thereby establishing the four-dimensional Soria conjecture under certain
conditions. Since the study of the four-dimensional Soria conjecture can
be reduced to the study of differentiation with respect to the following
rectangle basis, they proposed at the end of their paper the study of
\[
  (s,t,s^{\alpha_1}t^{\beta_1},s^{\alpha_2}t^{\beta_2}),\qquad
  \alpha_1\beta_2-\alpha_2\beta_1\ne 0.
\]
Equation~\eqref{eq:1.1} is a special case, with determinant $1/6$.

Stokolos~\cite{Stokolos2005} (Theorems 1 and 2 and Section 5) characterized weak type
$(1,1)$ by the number of pairwise incomparable rectangles after rounding the
side lengths up to dyadic scales, and raised the question of whether the
optimal logarithmic power is always an integer. This paper gives a precise
classification for four-dimensional two-parameter monomial families.

Rey~\cite{Rey2026} studied the Zygmund problem through slicing and the exponential
integrability of sparse antichains. Martikainen~\cite{Martikainen2026} (Theorems A and E)
treated the case in which one side length depends, nondecreasingly in each
variable, on the remaining free side lengths, and obtained a weak-type
$L(\log L)^{3/2}$ estimate for \eqref{eq:1.1}. This paper reduces the
logarithmic power for this model to $1$. For existing estimates for general
monomial families, see Corollary 7.10 of Martikainen~\cite{Martikainen2026}.

We first consider the four-dimensional Soria conjecture. Let $A$ be a real
$4\times 2$ matrix with row vectors $v_i=(a_i,b_i)$. Let $\mathcal{R}_A$
denote the family of all open axis-parallel rectangles in $\R^4$ whose
successive side lengths are
\[
  \left(s^{a_1}t^{b_1},s^{a_2}t^{b_2},s^{a_3}t^{b_3},s^{a_4}t^{b_4}\right),
  \qquad s,t>0
\]
with no restriction on position or volume. Define
\[
  M_Af(x)=\sup_{\substack{R\in\mathcal{R}_A\\x\in R}}
  \frac{1}{|R|}\int_R |f(y)|\,\mathrm{d}y,\qquad
  \Phi_d(u)=u(1+\log^+u)^d,\quad \Phi_d(0)=0.
\]

We have the following results.

\begin{theorem}\label{thm:1.1}
Let $a_i,b_i\ge 0$, $1\le i\le 4$. Then, for every
$f\in L^1_{\mathrm{loc}}(\R^4)$ and $\lambda>0$,
\begin{equation}\label{eq:1.2}
  |\{x:M_A f(x)>\lambda\}|\le C\int_{\R^4}\Phi_1(|f(x)|/\lambda)\,\mathrm{d}x.
\end{equation}
The constant $C$ is absolute. If $\rank A=2$, the logarithmic power $1$
is optimal. If $\rank A\le 1$, a weak-type $(1,1)$ estimate holds. If
every row is nonzero, then $\mathcal{R}_A$ differentiates
$L\log L_{\mathrm{loc}}(\R^4)$.
\end{theorem}

\begin{theorem}\label{thm:1.2}
Allow $a_i,b_i\in\R$. In the following, all rays have their endpoint at the
origin, and the boundary of every half-plane passes through the origin. Set
\[
  d(A)=
  \begin{cases}
    0, & \text{all four row vectors lie on a common ray},\\
    1, & \text{all four row vectors lie in a common closed half-plane, but on no common ray},\\
    2, & \text{no closed half-plane contains all four row vectors}.
  \end{cases}
\]
Then there is a uniform estimate, with constant independent of the matrix $A$,
\begin{equation}\label{eq:1.3}
  |\{M_A f>\lambda\}|\le C\int_{\R^4}\Phi_{d(A)}(|f|/\lambda)\,\mathrm{d}x.
\end{equation}
If a nonnegative nondecreasing function $\Psi$ satisfies $\Psi(0)=0$, and
\eqref{eq:1.3} remains valid with it in place of $\Phi_{d(A)}$ (with the
constant allowed to depend on $A$), then necessarily
$\Psi(u)\gtrsim_{A,\Psi}\Phi_{d(A)}(u)$ for all sufficiently large $u$.
\end{theorem}

We now discuss the higher-dimensional Soria conjecture. Given a nonempty set
$\Lambda\subset(0,\infty)^n$, let $\mathcal{R}(\Lambda)$ be the family of
all open axis-parallel rectangles whose side-length vectors belong to
$\Lambda$, and define
\[
  M_\Lambda f(x)=\sup_{\substack{R\in\mathcal{R}(\Lambda)\\x\in R}}
  \frac{1}{|R|}\int_R |f(y)|\,\mathrm{d}y,\qquad
  \Phi(t)=t(1+\log^+t),\qquad \Phi(0)=0.
\]

We have the following results.

\begin{theorem}\label{thm:1.3}
If there is a fixed ordering of the coordinates such that, for any
$\ell,\ell'\in\Lambda$, after deleting the zero entries of
\[
  (\ell_1-\ell'_1,\ldots,\ell_n-\ell'_n)
\]
in this ordering, the signs change at most once, then, for every $\lambda>0$,
\begin{equation}\label{eq:1.4}
  |\{x\in\R^n:M_\Lambda f(x)>\lambda\}|\le C_n
  \int_{\R^n}\Phi\!\left(\frac{|f(x)|}{\lambda}\right)\,\mathrm{d}x.
\end{equation}
Here $C_n$ is independent of the number of scales, the eccentricities of the
rectangles, and their volume ratios. Throughout what follows, the coordinates
are renumbered according to the fixed ordering above.
\end{theorem}

\begin{corollary}\label{thm:1.4}
Let $a_i,b_i\ge 0$, $1\le i\le n$. Then all rectangles with side lengths
\begin{equation}\label{eq:1.5}
  \ell_i=s^{a_i}t^{b_i},\qquad s,t>0,\quad 1\le i\le n
\end{equation}
satisfy \eqref{eq:1.4}.
\end{corollary}

Consequently, Soria's conjecture in higher dimensions also holds. In
particular, the four-dimensional rectangle family \eqref{eq:1.1} proposed
by Soria satisfies \eqref{eq:1.4}, and the logarithmic exponent $1$ is optimal.

The paper is organized as follows. Section~\ref{sec:2} develops the common
finite dyadic and combinatorial framework. Section~\ref{sec:3} proves
Theorems~\ref{thm:1.1} and~\ref{thm:1.2} in four dimensions.
Section~\ref{sec:4} proves Theorem~\ref{thm:1.3} and Corollary~\ref{thm:1.4}
in higher dimensions. Section~\ref{sec:5} states the multiparameter Soria-type
conjecture and a general iterated-logarithmic estimate, with an outline of
the proof method.

\section{A Common Dyadic and Combinatorial Framework}\label{sec:2}

This section is formulated in arbitrary dimensions and is used in both the
four-dimensional and the higher-dimensional proofs. It isolates the steps
that do not depend on monomial geometry: reconstruction of prefix averages,
the first threshold crossing, rectangular partial sums, and dyadic covering.

\subsection{The Finite Model and the Reconstruction Identity}\label{sec:2.1}

Let $N_i$ be nonnegative integers, and arrange
\[
  B=\{(i,r):1\le i\le n,\ 1\le r\le N_i\}
\]
lexicographically, with $i$ first and $r$ second. Denote this initial
arrangement by $\pi_0$ and the associated strict order by $<_0$. Let
$X=\{-1,1\}^B$, equipped with normalized counting measure $\mu$. For
$f\ge 0$ and $S\subset B$, define
\begin{equation}\label{eq:2.1}
  F_S(x)=2^{-|B\setminus S|}
    \sum_{\substack{y\in X\\ y_e=x_e\ (e\in S)}} f(y).
\end{equation}
Thus $F_{\varnothing}=\int f\,\mathrm{d}\mu$ and $F_B=f$. For
$0\le k_i\le N_i$, write
\[
  S(k)=\{(i,r):1\le r\le k_i\}.
\]
A prefix of an arrangement is any initial collection of its bits,
including the empty set and the full set.

We consider a finite sequence of arrangements $\pi_0,\ldots,\pi_M$.
Each step replaces adjacent bits $e,g$ in the order $e,g$ by $g,e$,
where $e<_0 g$ and the two bits belong to different coordinates.
Each pair is swapped at most once, and the order within each coordinate
remains unchanged. For an arrangement $\pi$, let $P_\pi(e)$ be the set of
bits preceding $e$. Abbreviate $Pe=P\cup\{e\}$ and $Peg=P\cup\{e,g\}$.
For an arbitrary set function $W$, define
\[
  d_e^\pi W=W(P_\pi(e)e)-W(P_\pi(e)),\qquad
  d_e^0 W=d_e^{\pi_0}W.
\]
If $P,e,g,\ldots$ changes to $P,g,e,\ldots$, set
\[
  \Delta_{eg}W=W(Peg)-W(Pe)-W(Pg)+W(P).
\]
For initially ordered pairs that are never swapped, define $\Delta_{eg}W=0$.
When $W(S)=F_S(x)$ is taken pointwise, abbreviate
\begin{equation}\label{eq:2.2}
  D_{eg}=\Delta_{eg}F,\qquad
  D_{eg}^*=\ind_{\{F_P\le 1\}}D_{eg},
\end{equation}
where $P=P(e,g)$ is the swap prefix. For unswapped pairs set $D_{eg}^*=0$.

\begin{lemma}\label{thm:2.1}
For every prefix $S$ of any arrangement in the sequence,
\begin{equation}\label{eq:2.3}
  W(S)=W(\varnothing)+\sum_{e\in S}d_e^0 W
  -\sum_{\substack{e<_0g\\e\notin S,\ g\in S}}\Delta_{eg}W.
\end{equation}
In particular, the same identity holds with $W(S)=F_S(x)$ and
$\Delta_{eg}W=D_{eg}(x)$.
\end{lemma}

\begin{proof}
Telescoping along the arrangement containing $S$ gives
$W(S)=W(\varnothing)+\sum_{e\in S}d_e^\pi W$. A swap changes only the
increments of $e$ and $g$: the former increases by $\Delta_{eg}W$, while
the latter decreases by the same amount. If both bits lie in $S$ or both
lie outside it, their total contribution is unchanged. Of two bits that
have been swapped, $g$ precedes $e$, so a prefix cannot contain $e$
without containing $g$. Conversely, if $e<_0g$, $e\notin S$, and $g\in S$,
their relative order must have been reversed. This proves \eqref{eq:2.3}.
\end{proof}

\subsection{First Crossing and Rectangular Partial Sums}\label{sec:2.2}

Let $B_{\mathrm{ini}}$ be the maximum of all prefix averages in the initial
arrangement, and let $B_{\mathrm{all}}$ be the maximum of all prefix averages
over all arrangements in the sequence.

\begin{lemma}\label{thm:2.2}
If $B_{\mathrm{ini}}(x)\le 1/(2n)$ and $B_{\mathrm{all}}(x)>1$, then
there is a prefix $S=S(k)$ such that
\begin{equation}\label{eq:2.4}
  \left|\sum_{i<j}\sum_{\substack{r>k_i\\s\le k_j}}
    D^*_{(i,r),(j,s)}(x)\right|>\frac{1}{2}.
\end{equation}
\end{lemma}

\begin{proof}
Take the first arrangement having a prefix average exceeding $1$ at $x$,
and let $S$ be such a prefix. Every swap appearing in \eqref{eq:2.3} has
already occurred, and its common prefix $P$ is a prefix of the arrangement
before the swap. Hence $F_P(x)\le 1$, so every $D_{eg}$ can be replaced by
$D_{eg}^*$ at this point.

The order within each coordinate is unchanged, so $S=S(k)$. In the initial
arrangement, each coordinate occupies a consecutive segment. After
including $F_{\varnothing}$ in the first segment, the contribution of the
first segment is an initial prefix average, while every other segment
contributes the difference of two initial prefix averages. Their absolute
values are all at most $B_{\mathrm{ini}}(x)$. Thus the absolute value of
the sum of the first two terms in \eqref{eq:2.3} is at most
$nB_{\mathrm{ini}}(x)\le 1/2$, which yields \eqref{eq:2.4}.
\end{proof}

For $1\le i<j\le n$, define
\[
  T_{ij}=\max_{\substack{0\le a\le N_i\\0\le b\le N_j}}
  \left|\sum_{r>a,\ s\le b}D^*_{(i,r),(j,s)}\right|.
\]

\begin{lemma}\label{thm:2.3}
For every $i<j$,
\begin{equation}\label{eq:2.5}
  \|T_{ij}\|_2^2\le 64\sum_{r,s}\|D^*_{(i,r),(j,s)}\|_2^2.
\end{equation}
\end{lemma}

\begin{proof}
Fix $i<j$ and write $U_{rs}=D^*_{(i,r),(j,s)}$ and $G=\sum_{r,s}U_{rs}$.
Let $E_a^i$ denote fixing the first $a$ bits in coordinate $i$ and averaging
over all subsequent bits, leaving every other coordinate unchanged. For an
actual swap, adjacency and the fixed within-coordinate orders imply that
$P$ contains exactly the first $r-1,s-1$ bits in coordinates $i,j$. The
four-cell expansion therefore gives
\[
  U_{rs}=\ind_{\{m\le 1\}}d\,x_{(i,r)}x_{(j,s)},
\]
where $m,d$ depend only on $P$-bits (in any coordinate). Consequently,
\[
  E_a^i U_{rs}=\ind_{\{a\ge r\}}U_{rs},\qquad
  E_b^j U_{rs}=\ind_{\{b\ge s\}}U_{rs}.
\]
If two terms have different indices, averaging over a differing bit with
the larger index shows that they are orthogonal. Hence
\[
  \|G\|_2^2=\sum_{r,s}\|U_{rs}\|_2^2,\qquad
  \sum_{r>a,\ s\le b}U_{rs}=(I-E_a^i)E_b^jG.
\]
Write $M_i h=\max_a E_a^i|h|$. The absolute value of $(I-E_a^i)E_b^jG$
is at most $2M_i(M_jG)$. The one-dimensional dyadic maximal inequality
$\|M_i h\|_2\le 2\|h\|_2$ now gives \eqref{eq:2.5}.
\end{proof}

The next proposition reduces every finite-model estimate in the paper to
two inputs: a swap sequence making all target sets prefixes, and a
square-sum bound for the truncated mixed differences.

\begin{proposition}\label{thm:2.4}
Let $K\subset\prod_i\{0,\ldots,N_i\}$ be nonempty. Suppose that every
target set $S(k)$, $k\in K$, is a prefix of some arrangement in the swap
sequence, and that
\begin{equation}\label{eq:2.6}
  \sum_{i<j}\sum_{r,s}\|D^*_{(i,r),(j,s)}\|_2^2
  \le \mathcal{E}\int_X f\log(1+f)\,\mathrm{d}\mu.
\end{equation}
Then, with $p_n=n(n-1)/2$,
\begin{equation}\label{eq:2.7}
  \mu\left\{\max_{k\in K}F_{S(k)}>1\right\}
  \le (2n+256p_n\mathcal{E})\int_X\Phi(f)\,\mathrm{d}\mu.
\end{equation}
\end{proposition}

\begin{proof}
Selecting the first dyadic pieces on which the initial prefix averages
exceed $1/(2n)$ gives
\[
  \mu\{B_{\mathrm{ini}}>1/(2n)\}\le 2n\int_X f\,\mathrm{d}\mu.
\]
If $B_{\mathrm{ini}}\le 1/(2n)$ and $B_{\mathrm{all}}>1$,
Lemma~\ref{thm:2.2} implies $\sum_{i<j}T_{ij}>1/2$. Therefore, by
Cauchy--Schwarz and Lemma~\ref{thm:2.3},
\begin{align*}
  \mu\{B_{\mathrm{all}}>1\}
  &\le 2n\int_X f\,\mathrm{d}\mu
      +\mu\left\{\sum_{i<j}T_{ij}>\frac{1}{2}\right\}\\
  &\le 2n\int_X f\,\mathrm{d}\mu+4p_n\sum_{i<j}\|T_{ij}\|_2^2\\
  &\le 2n\int_X f\,\mathrm{d}\mu
      +256p_n\sum_{i<j}\sum_{r,s}\|D^*_{(i,r),(j,s)}\|_2^2.
\end{align*}
The assumption \eqref{eq:2.6} and $t\log(1+t)\le\Phi(t)$ prove
\eqref{eq:2.7}, because every target average is at most $B_{\mathrm{all}}$.
\end{proof}

\subsection{Dyadic Product Grids and Finite Encoding}\label{sec:2.3}

\begin{lemma}\label{thm:2.5}
For $\delta=0,1/3$, consider the one-dimensional grids
\[
  \mathcal{D}_\delta=\{2^p[m,m+1)+(-1)^p\delta:p,m\in\mathbb{Z}\}.
\]
Every interval of length $\ell_i$ is contained in an interval from one of
these two grids at the scale
\begin{equation}\label{eq:2.8}
  p_i=\lfloor\log_2(3\ell_i)\rfloor+1,\qquad
  3\ell_i<2^{p_i}\le 6\ell_i.
\end{equation}
Consequently, every rectangle $R\subset\R^n$ is contained in a rectangle
$Q_R$ belonging to one of $2^n$ product grids, with $|Q_R|\le 6^n|R|$.
Moreover,
\begin{equation}\label{eq:2.9}
  \Phi(6^nt)\le 6^n(1+n\log 6)\Phi(t),\qquad t\ge 0.
\end{equation}
\end{lemma}

\begin{proof}
Adjacent scales are nested because $3\delta$ is an integer. At the same
scale $2^p$, the minimum distance between the boundaries of the two grids
is $2^p/3$. Hence the interval cannot meet the boundaries of both grids
at the scale chosen by \eqref{eq:2.8}. Coordinate-wise selection proves
the covering assertion, and the last inequality follows directly from the
definition of $\Phi$.
\end{proof}

We also fix the following finite encoding. On a fixed product grid, first
restrict the logarithmic side lengths to $-K\le p_i\le K$. Every such
grid rectangle lies in a unique grid cube $Q$ of side length $2^K$, apart
from grid boundaries. Bisect each side of $Q$ successively $2K$ times and
replace $|f|/\lambda$ on each minimal cube by its average there. Encoding
the left and right halves by $-1,1$ identifies the minimal cubes with $X$,
where $N_i=2K$. Normalized counting measure is then normalized volume,
side length $2^{p_i}$ corresponds to depth $k_i=K-p_i$, and the
grid-rectangle average is exactly $F_{S(k)}$.

\section{Proofs in the Four-Dimensional Case}\label{sec:3}

This section proves Theorems~\ref{thm:1.1} and~\ref{thm:1.2}. It uses the
finite model, the first-crossing argument, and the dyadic encoding from
Section~\ref{sec:2}; the new inputs are the line parametrization of
four-dimensional monomials and a four-dimensional square-sum estimate.

\subsection{Four-Dimensional Geometry and Energy Estimates}\label{sec:3.1}

\subsubsection{From General Monomials to Four Families of Lines}\label{sec:3.1.1}

\paragraph{From Two Free Side Lengths to General Exponents}
Suppose that $A$ is nonnegative and has rank two. Among its nonzero rows,
choose the two vectors forming the smallest and largest angles with the
positive horizontal axis. After rearrangement, denote them by $v_1,v_2$.
Then
\[
  v_i=\alpha_{i-2}v_1+\beta_{i-2}v_2,\qquad
  \alpha_{i-2},\beta_{i-2}\ge 0,\quad i=3,4.
\]
Set $u=s^{a_1}t^{b_1}$ and $v=s^{a_2}t^{b_2}$. The transformation in
logarithmic coordinates is invertible, so $u,v$ range independently over
the positive half-axis, and the four side lengths become
\[
  \Bigl(u,v,u^{\alpha_1}v^{\beta_1},u^{\alpha_2}v^{\beta_2}\Bigr)\,.
\]
If all four rows are nonzero and lie along only two rays, the side lengths
can be grouped in Zygmund's manner. If two rows lie on the same boundary
ray, for example $v_3=\gamma v_1$ with $\gamma>0$, then the first and third
side lengths are $u,u^\gamma$ and can be ordered according to the same
parameter. If the four rows are pairwise non-collinear, then each of the last
two side lengths varies with both $u$ and $v$.

\paragraph{A Single Ray}
If $v_i=\gamma_i(\alpha,\beta)$ with $\gamma_i\ge 0$, all four side lengths
are nondecreasing functions of $s^\alpha t^\beta$. Given finitely many
rectangles on which the average exceeds $\lambda$, successively select one
with the largest side lengths and delete all rectangles intersecting it.
Every deleted rectangle lies within the concentric triple of the selected
rectangle. The selected rectangles are pairwise disjoint, so the measure
of the original union is at most $3^4\|f\|_1/\lambda$. Weak type $(1,1)$
follows by taking finite covers of compact subsets of the superlevel set.
This treats $d(A)=0$ and, for nonnegative $A$, $\rank A\le 1$.

\paragraph{Parametrization by Lines and Reduction by Limits}
First suppose that there exists $w\in\R^2$ such that $c_i=v_i\cdot w>0$.
Choose $u$ linearly independent of $w$, and set
\[
  (\log s,\log t)=zu-hw,\qquad \theta_i=\frac{v_i\cdot u}{c_i}.
\]
Suppose further that the $\theta_i$ are pairwise distinct, and rearrange
the coordinates so that $\theta_1>\cdots>\theta_4$. Then
\[
  \log\ell_i=c_i(\theta_i z-h).
\]
In particular, for nonnegative exponents with no zero row, one may take
$w=(1,1)$ and $u=(1,0)$, in which case $c_i=a_i+b_i$ and
$\theta_i=a_i/(a_i+b_i)$. The $c_i$ are not required to be equal below.

The closed-half-plane condition requires only the existence of $w\ne 0$
such that $v_i\cdot w\ge 0$. Slightly moving each row into the open
half-plane while avoiding parallel directions gives $A_m\to A$ satisfying
the strict conditions above. Fix the center and the parameters $s,t$; the
endpoints of the rectangles then vary continuously. If an original open
rectangle contains $x$ and the corresponding average is greater than
$\lambda$, the same remains true for all sufficiently large $m$. Hence
\[
  \{M_A f>\lambda\}\subset\liminf_m\{M_{A_m}f>\lambda\}.
\]
By Fatou's lemma, it suffices to prove a uniform upper bound in the strict case.

\paragraph{The Explicit Swap Sequence}
By Lemma~\ref{thm:2.5}, it suffices to work on one product grid. Fix $K$
and a grid cube $Q$, and use the finite encoding in Section~\ref{sec:2.3}
with $n=4$, denoting the resulting minimal-cube average of $|f|/\lambda$
by $f_0$. By \eqref{eq:2.8}, $r\le k_i$ is equivalent to
$3\ell_i<2^{K-r}$, that is,
\begin{equation}\label{eq:3.1}
  \theta_i z+\frac{r+\log_2 3-K}{c_i}<h.
\end{equation}
Regard each bit $(i,r)$ as a line whose height is given by the left-hand
side. Arrange the bits in increasing order of height; then $S(k)$ is a
prefix of the arrangement.

Let $z$ vary from $-\infty$ to $+\infty$. The initial arrangement is divided
into four blocks according to coordinates $1,2,3,4$, while the block order
in the final arrangement is $4,3,2,1$. Within each coordinate, the bits are
always ordered by increasing $r$. At each intersection, the lines passing
through that point occupy a consecutive segment of the arrangement. To the
left of the intersection, the line with larger slope comes first; to the
right, the line with smaller slope comes first. Reverse this segment by
adjacent swaps, swapping each pair only once. Intersections at the same
abscissa but different heights correspond to disjoint consecutive segments
and can be treated successively. Because of the strict inequality in
\eqref{eq:3.1}, a segment of equal height at an intersection is either
entirely selected or entirely omitted, so the arrangement on either side of
the intersection may be used.

This gives an admissible swap sequence in the sense of Section~\ref{sec:2.1}.
Every target set $S(k)$ is a prefix, and any two bits from different
coordinates are swapped exactly once.

\subsubsection{A Special Convex Function and the Four-Dimensional Square Sum}\label{sec:3.1.2}

\begin{lemma}\label{thm:3.1}
Along the explicit four-dimensional swap sequence with $N=2K$,
\begin{equation}\label{eq:3.2}
  \sum_{i<j}\sum_{r,q=1}^N \|D^*_{(i,r),(j,q)}\|_2^2
  \le 120\int_X f_0\log(1+f_0)\,\mathrm{d}\mu.
\end{equation}
\end{lemma}

\begin{proof}
Suppose that $\psi''>0$ and $b=1/\psi''$ is concave. Then
\[
  L_\psi(u,v)=\frac12[\psi(u)+\psi(v)]-\psi((u+v)/2)
\]
is jointly convex. By the Cauchy--Schwarz inequality and the concavity
of $b$, its second derivative in the direction $(\alpha,\beta)$ is
\[
  \frac12\left(\frac{\alpha^2}{b(u)}+\frac{\beta^2}{b(v)}\right)
  -\frac{(\alpha+\beta)^2}{4b((u+v)/2)}
  \ge\frac{(\alpha+\beta)^2}{2(b(u)+b(v))}
  -\frac{(\alpha+\beta)^2}{4b((u+v)/2)}\ge 0.
\]
Fix all bits in $P=P(e,g)$, and write $\varepsilon=x_e,\eta=x_g$, each
taking the values $\pm1$. Write
\[
  F_{Peg}=m+u\varepsilon+v\eta+\xi\varepsilon\eta,\quad
  F_P=m,\quad F_{Pe}=m+u\varepsilon,\quad F_{Pg}=m+v\eta.
\]
Then $D_{eg}=\xi\varepsilon\eta$. Let $a^+,a^-$ be the two rows of $F_{Peg}$
arranged according to $\varepsilon=\pm1$, and let $\operatorname{Av}$
denote the average over the four cells. Then
\begin{align*}
  J_\psi&=\operatorname{Av}[\psi(F_{Peg})-\psi(F_{Pe})-\psi(F_{Pg})+\psi(F_P)]\\
        &=\frac12[L_\psi(a^+)+L_\psi(a^-)]-L_\psi((a^++a^-)/2)\ge 0.
\end{align*}
Direct expansion gives $J_{t^2}=\xi^2$.

Take $\phi(0)=\phi'(0)=0$, and set
\[
  \phi''(t)=
  \begin{cases}
    (1+t)^{-1}+1/5, & 0\le t\le 4,\\
    4/(t+6),        & t>4.
  \end{cases}
\]
On $[0,4]$, $1/\phi''$ equals $5(1+t)/(6+t)$; thereafter it is the tangent
line to this function at $4$. Hence it is positive and concave globally.
Therefore $J_\phi\ge 0$. If $m\le 1$, the four cells are nonnegative, their
sum is $4m$, and all lie in $[0,4]$. In this case, $1/\psi''=1+t$ for
$\psi(t)=\phi(t)-t^2/10$, and applying the criterion above again gives
\[
  J_\phi\ge \xi^2/10.
\]
Set $H(S)=\int_X\phi(F_S)\,\mathrm{d}\mu$. Averaging over the bits in $P$ gives
\[
  \Delta_{eg}H\ge\|D^*_{eg}\|_2^2/10.
\]
Set $B_a=\{(i,r)\in B:i\le a\}$. Since $B_a^c$ is a final segment of the
initial arrangement and a prefix of the final arrangement, applying
\eqref{eq:2.3} to it gives
\[
  \sum_{i\le a<j}\sum_{r,q}\Delta_{(i,r),(j,q)}H
  =H(\varnothing)+H(B)-H(B_a)-H(B_a^c)\le H(B).
\]
Here we used Jensen's inequality and $H\ge 0$. Summing over $a=1,2,3$,
each term occurs exactly $j-i$ times. Since $\phi''(t)\le 4/(1+t)$, we have
$\phi(t)\le 4t\log(1+t)$, which yields \eqref{eq:3.2}.
\end{proof}

\subsection{Proofs of Theorems \ref{thm:1.1} and \ref{thm:1.2}}\label{sec:3.2}

\subsubsection{Upper Bounds for the Maximal Operator}\label{sec:3.2.1}

\paragraph{The Closed-Half-Plane Case}
Fix one product grid and a finite scale $K$. The line construction in
Section~\ref{sec:3.1.1} makes every target set a prefix of an admissible swap
sequence, and Lemma~\ref{thm:3.1} verifies \eqref{eq:2.6} with
$\mathcal E=120$. Proposition~\ref{thm:2.4}, with $n=4$, therefore gives a
uniform estimate for all prefix averages, and hence for the target grid
averages in the finite model. By Jensen's inequality,
\[
  |Q|\int_X \Phi_1(f_0)\,\mathrm{d}\mu
  \le \int_Q \Phi_1(|f|/\lambda)\,\mathrm{d}x.
\]
Summing over $Q$ and letting $K\to\infty$ gives the estimate on the fixed
grid. Lemma~\ref{thm:2.5} and \eqref{eq:2.9} cover arbitrary translates
with a constant independent of $K$ and of the exponents. The limiting
argument in Section~\ref{sec:3.1.1} then yields \eqref{eq:1.2} and proves
the maximal estimate in Theorem~\ref{thm:1.2} when $d(A)=1$.

\paragraph{Arbitrary Real Exponents}
Only $d(A)=2$ remains. Draw a line through the origin and one nonzero row
vector; at least two of the other three rows lie on the same closed side.
Suppose that the first three rows lie in a common closed half-plane. Set the
fourth row equal to zero, and apply the closed-half-plane estimate proved
above to $g\otimes 1_{(0,1)}$. On $\R^3\times(0,1)$ this gives the
three-dimensional estimate for the maximal operator $T_{(0,1)}$ associated
with the first three rows. It suffices to take rational centers and rational
positive parameters, so the successively applied operator $G=T_{(0,1)}f$ is
measurable. Let $H$ be the interval maximal operator in the fourth variable.
Fubini's theorem gives $M_A f\le HG$. First suppose that $f$ is bounded and
compactly supported. With $G_1=G\ind_{\{G>\lambda/2\}}$ and
$f_1=f\ind_{\{|f|>u/2\}}$, truncation gives
\[
  |\{HG>\lambda\}|\lesssim \lambda^{-1}\int_{\{G>\lambda/2\}}G_1,
  \qquad
  |\{G>u\}|\lesssim \int_{\{|f|>u/2\}}\Phi_1(2|f|/u)\,\mathrm{d}x.
\]
Apply the one-dimensional weak-type estimate and the estimate for
$T_{(0,1)}$ to $G_1$ and $f_1$, respectively. Integrating over levels and
interchanging the order of integration, the contribution at each point is
at most a constant times
\[
  \Phi_1(4|f|/\lambda)
  +\lambda^{-1}\int_{\lambda/2}^{\max(\lambda/2,2|f|)}
    \Phi_1(2|f|/u)\,\mathrm{d}u
  \lesssim \Phi_2(|f|/\lambda).
\]
Monotone approximation then gives \eqref{eq:1.3}. This completes the proof
of all the upper bounds in Theorems~\ref{thm:1.1} and~\ref{thm:1.2}.

\subsubsection{Lower Bounds for the Optimal Logarithmic Powers}\label{sec:3.2.2}

Suppose that \eqref{eq:1.3} remains valid with $\Psi$ in place of
$\Phi_{d(A)}$. The unit cube belongs to $\mathcal R_A$. Choose a set of
volume $2/u$ within it, and test with its indicator function at height
$1/u$. This gives $\Psi(u)\gtrsim u$ for $u\ge 2$. Below, let
$d=d(A)\in\{1,2\}$.

\paragraph{Choice of Parameters}
We select from the original family a subfamily with side lengths
$2^{u_i\cdot y}$, where $y\in\R^d$, the four vectors $u_i$ span $\R^d$,
and there exist weights satisfying
\begin{equation}\label{eq:3.3}
  \rho_i>0,\qquad \sum_i\rho_i=1,\qquad \sum_i\rho_i u_i=0.
\end{equation}
When $d=1$, two nonzero row vectors point in different directions, so one
can choose $w$ such that the four numbers $u_i=v_i\cdot w$ take both
positive and negative values; set $(\log_2 s,\log_2 t)=yw$. When $d=2$,
take $u_i=v_i$. By the separation theorem, the condition that no closed
half-plane through the origin contains all the $v_i$ is equivalent to the
origin lying in the interior of their convex hull. In both cases, the origin
lies in the interior of $\operatorname{conv}\{u_i\}$. Write
$-\varepsilon\sum_i u_i$ as a convex combination for sufficiently small
$\varepsilon>0$, add $\varepsilon$ to each coefficient, and normalize to
obtain \eqref{eq:3.3}.

After rearrangement, suppose that $u_1,\ldots,u_d$ are linearly independent.
For $j\in\{1,\ldots,N\}^d$, determine $y_j$ by
\[
  \rho_i u_i\cdot y_j=3j_i,\qquad 1\le i\le d
\]
Choose a sufficiently large fixed integer $B_0$, and set $K=B_0N$ so that
$|u_i\cdot y_j|\le K/2$ and $K\rho_i\ge 8$ for all $i,j$. This is possible
because $|y_j|\lesssim_A N$.

\paragraph{Choice of Dyadic Bits}
In $Q=[0,2^K)^4$, successively bisect each coordinate $2K$ times and encode
the bits by $0,1$. Hagelstein, Oniani, and Stokolos~\cite{HagelsteinOnianiStokolos2023} select half of
the intervals level by level at prescribed dyadic scales. Here the weights
$\rho_i$ determine the selection scales in the coordinates. In the $i$th
coordinate, retain those bits $r$ satisfying
\[
  \lfloor\rho_i r\rfloor>\lfloor\rho_i(r-1)\rfloor
\]
Let $E$ be the set of points all of whose retained bits are $0$. Write
\[
  k_i(j)=K-\lfloor u_i\cdot y_j\rfloor,\quad
  m_i(j)=\lfloor\rho_i k_i(j)\rfloor,\quad
  m(j)=\sum_i m_i(j),\quad D=\sum_i\lfloor 2K\rho_i\rfloor.
\]
By \eqref{eq:3.3}, $K\le \sum_i\rho_i k_i(j)<K+1$, and hence
\[
  K-3\le m(j)\le K,\qquad 2K-3\le D\le 2K,\qquad |E|=2^{-D}|Q|.
\]
In each coordinate, set every retained bit among the first $k_i(j)$ bits
equal to $0$, and in each of the first $d$ coordinates set the first
subsequent retained bit equal to $1$. Denote the resulting set by $P_j$.
Since
\[
  \lfloor 2K\rho_i\rfloor-m_i(j)\ge K\rho_i/2-1-\rho_i>0,
\]
all the required subsequent bits exist. For $i\le d$,
\[
  m_i(j)=\lfloor\rho_i K\rfloor-3j_i+\delta_i(j),\qquad
  \delta_i(j)\in\{0,1\}.
\]
Thus distinct $j$ prescribe distinct first retained bits taking the value
$1$ in some coordinate. Consequently, the $P_j$ are pairwise disjoint, and
\[
  |P_j|=2^{-m(j)-d}|Q|.
\]

\paragraph{Testing the Maximal Operator}
For $x\in P_j$, the average of $\ind_E$ over the grid rectangle of depth
$k_i(j)$ is exactly $2^{m(j)-D}$, because subsequent bits are unrestricted
by that rectangle. Concentrically enlarge each side from
$2^{\lfloor u_i\cdot y_j\rfloor}$ to $2^{u_i\cdot y_j}$. Ignoring grid
boundaries, we obtain
\[
  M_A\ind_E(x)\ge 2^{m(j)-D-4}>2^{-K-8}.
\]
Hence
\[
  N^d 2^{-K-d}|Q|\le \left|\bigcup_j P_j\right|
  \le C_A 2^{-D}|Q|\Psi(2^{K+8}).
\]
Thus $\Psi(2^{K+8})\gtrsim 2^K K^d$, with the implicit constant also
depending on the constant in the hypothesis. Since $K=B_0N$, the ratio
between successive testing values is fixed, and monotonicity gives the lower
bound for all sufficiently large $u$. This completes the optimality proof
in Theorem~\ref{thm:1.2}; taking nonnegative exponents with $\rank A=2$
also gives the optimality of the logarithmic power $1$ in
Theorem~\ref{thm:1.1}.

\paragraph{A Direct Counterexample}
For $(s,s^{-1},t,t^{-1})$, take $s=2^j,t=2^k$, $1\le j,k\le N$. Take the
corresponding open rectangles whose coordinate intervals all have left
endpoint zero. They all have volume $1$ and contain
\[
  E=(0,1)\times(0,2^{-N})\times(0,1)\times(0,2^{-N}).
\]
The portions of these rectangles with $x_1>2^{j-1},x_3>2^{k-1}$ are
pairwise disjoint and each has volume $1/4$. Thus, when testing at height
$|E|/2$, the left-hand side is at least $N^2/4$, whereas the right-hand
side of \eqref{eq:1.2} is only $O(N)$.

\subsubsection{The Differentiation Theorem and Its Optimality}\label{sec:3.2.3}

The family $\mathcal R_A$ contains rectangles of arbitrarily small diameter
if and only if
\begin{equation}\label{eq:3.4}
  \text{there exists }w\in\R^2\text{ such that }v_i\cdot w>0
  \quad(i=1,2,3,4).
\end{equation}
Indeed, if all four side lengths are simultaneously less than $1$, take
$w=-(\log s,\log t)$. Conversely, letting $h\to\infty$ along
$(\log s,\log t)=-hw$ makes every side length tend to zero. For nonnegative
exponents, \eqref{eq:3.4} requires precisely that there be no zero row.

\begin{theorem}\label{thm:3.2}
Suppose that \eqref{eq:3.4} holds. If $\rank A=1$, let
$f\in L^1_{\mathrm{loc}}(\R^4)$. If $\rank A=2$, let
$f\in L\log L_{\mathrm{loc}}(\R^4)$. Then, for almost every $x\in\R^4$,
\begin{equation}\label{eq:3.5}
  \lim_{\substack{x\in R\in\mathcal R_A\\ \operatorname{diam}R\to 0}}
  \frac{1}{|R|}\int_R |f(y)-f(x)|\,\mathrm{d}y=0.
\end{equation}
In the rank-two case, for every Young function $\Psi$ satisfying
$\Psi(t)=o(t\log t)$, there exists a nonnegative periodic function
$f\in L^\Psi_{\mathrm{loc}}(\R^4)$ for which the upper limit of the
rectangle averages is infinite almost everywhere.
\end{theorem}

\begin{proof}
Let $d=\rank A-1$. By \eqref{eq:3.4}, $d(A)=d$. Fix a bounded cube $Q$,
and set $h=f\ind_{2Q}$. For $x\in Q$, all sufficiently small rectangles in
\eqref{eq:3.5} lie in $2Q$. Denote the upper limit on the left-hand side by
$O(x)$. By openness and the continuity of the averages in the endpoints, it
suffices to use rectangles with rational centers and parameters, so $O(x)$
is measurable. For every $g\in C_c(\R^4)$,
\[
  O(x)\le M_A(h-g)(x)+|h(x)-g(x)|.
\]
By \eqref{eq:1.3},
\[
  |\{x\in Q:O(x)>2\varepsilon\}|
  \le (C+1)\int_{\R^4}\Phi_d(|h-g|/\varepsilon)\,\mathrm{d}x.
\]
For fixed $\varepsilon>0$, first truncate the large values of $h$ and
then use a smooth approximation. Since $\Phi_d(2t)\lesssim\Phi_d(t)$ and
$\Phi_d(t)\lesssim t$ on bounded intervals, the right-hand side can be
made arbitrarily small. Taking countable sequences $\varepsilon\downarrow 0$
and $Q\uparrow\R^4$ gives \eqref{eq:3.5}. This also proves the
differentiation assertion in Theorem~\ref{thm:1.1}.

We now construct the counterexample in the rank-two case. R. Fefferman and
Pipher~\cite{FeffermanPipher2005} asked to what extent a subfamily of fixed volume can
reflect the properties of the full maximal operator. Here we use rectangles
of volume $1$ and their common dilation to prove the optimality of the
differentiation condition.

Choose a nonzero vector $u$ such that $\sum_i v_i\cdot u=0$. Since $A$
has rank two, the numbers $b_i'=v_i\cdot u$ are not all zero. After
suitable dilation and rearrangement, we may assume that $b_1'=1$. Let
$R_j$ be the rectangle centered at the origin with side lengths
$2^{jb_i'}$, $1\le j\le N$. All these rectangles have volume $1$. Set
\[
  E=\bigcap_j R_j,\qquad H=\bigcup_j R_j.
\]
Using the shortest side in each coordinate and the mutually disjoint portions
\[
  R_j\cap\{2^{j-2}<|x_1|<2^{j-1}\}
\]
we obtain
\[
  |E|=\delta_N=2^{-c(N-1)},\qquad
  c=\frac{1}{2}\sum_i |b_i'|>0,\qquad |H|\ge N/2.
\]
Fix $m\ge 1$, and change the base-two logarithmic parameters $ju$ of the
rectangles to $ju-hw$; that is, dilate the $i$th coordinate by
$2^{-hv_i\cdot w}$. Choose $h$ sufficiently large that the diameter of the
union is less than $2^{-m}$. After injective projection onto the unit torus,
continue to denote the intersection and union by $E,H$. If each rectangle
now has volume $\tau$, then
\[
  |E|=\tau\delta_N,\qquad |H|\ge N\tau/2.
\]
For any uncovered set $U$, the average over translates is
\[
  \int |U\cap(H+y)|\,\mathrm{d}y=|U||H|.
\]
Thus a translate can be chosen for which the remaining measure is at most
$(1-|H|)|U|$. Taking $\lceil m/|H|\rceil$ translates, the uncovered part
has measure at most $e^{-m}$. The union $G_{m,N}$ of the corresponding
translated sets $E$ satisfies
\[
  |G_{m,N}|\le 2(m+1)\delta_N/N.
\]
Take $f_{m,N}=(m/\delta_N)\ind_{G_{m,N}}$, extended periodically. At every
covered point, there is a rectangle of diameter less than $2^{-m}$ on
which the average of $f_{m,N}$ is at least $m$. For each $m$ separately,
choose $N=N_m$ sufficiently large that
\[
  \int_{\mathbb T^4}\Psi(2^m f_{m,N})
  \le \frac{2(m+1)\delta_N}{N}\Psi(2^m m/\delta_N)\le 1,
\]
which is guaranteed by $\Psi(t)=o(t\log t)$. Let
$f=\sum_{m\ge 1}f_{m,N_m}$. Convexity gives
\[
  \int_{\mathbb T^4}\Psi(f)
  \le \sum_{m\ge 1}2^{-m}\int_{\mathbb T^4}\Psi(2^m f_{m,N_m})
  \le \sum_{m\ge 1}2^{-m}=1.
\]
The uncovered parts have summable measures, so the upper limit of the
rectangle averages is infinite at almost every point.
\end{proof}

\section{Proofs in the Higher-Dimensional Case}\label{sec:4}

This section proves Theorem~\ref{thm:1.3} and Corollary~\ref{thm:1.4}, and discusses
differentiation for general nonnegative monomial families and common weights for
finite rectangle families. It uses only the general framework in Section~\ref{sec:2},
not the four-dimensional estimates. The new inputs are the strong separation
property, two convex functions, and a weighted potential.

\subsection{Strong Separation and the Construction of Swaps}\label{sec:4.1}

We use the finite model $B,X,\mu,F_S,S(k)$ and the notion of an admissible swap
sequence from Section~\ref{sec:2.1}. Let $K\subset\prod_i\{0,\ldots,N_i\}$ be
nonempty, and suppose that, for any $k,l\in K$, after deleting the zero entries
of $k-l$, its signs change at most once.

If $S=S(k)$ and $T=S(l)$, then bits in $S\setminus T$ occur only in coordinates
with $k_i>l_i$, and bits in $T\setminus S$ occur only in coordinates with
$k_i<l_i$. Thus, when both difference sets are nonempty, every bit in one
difference set precedes every bit in the other in the initial order. This is the
strong separation property of the set family; see Proposition~5 in Magyar~\cite{Magyar1998}.
We now give a direct proof of the required construction.

\begin{lemma}\label{thm:4.1}
There is an admissible sequence of arrangements $\pi_0,\ldots,\pi_M$ such that
every target set $S(k)$ is a prefix of some arrangement. Each pair of bits is
swapped at most once, and the order of bits within each coordinate remains unchanged.
\end{lemma}

\begin{proof}
Read the indicator vectors of the target sets in the initial bit order, and
process them successively in lexicographic order with $1$ taking precedence
over $0$. Maintain the following property: if some target set $T$ that has not
yet been completely processed contains $u$ but not $v$, and $u<_0 v$, then
$u$ still precedes $v$ in the current arrangement. This property holds in the
initial arrangement.

When processing $S$, as long as it is not yet a prefix, find currently adjacent
bits $e\notin S,g\in S$, with $e$ coming first. Applying the property above to
$S$ gives $e<_0 g$. The two bits cannot belong to the same coordinate, because
$S$ takes an initial segment in every coordinate. If some target set $T$ still
to be processed contains $e$ but not $g$, then $e\in T\setminus S,g\in S\setminus T$.
Strong separation forces all of $T\setminus S$ to precede all of $S\setminus T$,
so $T$ should have been processed before $S$, a contradiction. The property
remains valid after the swap. Every swap decreases by one the sum of the
positions of the bits belonging to $S$, so a prefix must be reached after
finitely many steps. Processing the target sets successively proves the claim.
\end{proof}

\subsection{Local Square Estimates from Two Convex Functions}\label{sec:4.2}

For $c>0$ and $t\ge0$, define
\[
  \phi_c(t)=(t+c)\log(1+t/c)-t,\qquad
  H_c(S)=\int_X\phi_c(F_S)\,\mathrm{d}\mu.
\]
Since $\phi_c''(t)=1/(t+c)>0$, Jensen's inequality shows that $H_c$ is
nondecreasing with respect to set inclusion. For an actual swap in
\eqref{eq:2.2}, set
\begin{equation}\label{eq:4.1}
  \Delta_c(e,g)=H_c(Peg)-H_c(Pe)-H_c(Pg)+H_c(P).
\end{equation}

\begin{lemma}\label{thm:4.2}
For every swap, $\Delta_c(e,g)\ge0$. Moreover,
\begin{equation}\label{eq:4.2}
  \|D_{eg}^*\|_2^2\le312\left(\Delta_1(e,g)+\Delta_2(e,g)\right).
\end{equation}
\end{lemma}

\begin{proof}
Fix the bits in $P$, let $\varepsilon=x_e,\eta=x_g$ each take the values $\pm1$,
and let $\operatorname{Av}$ denote the equally weighted average over the four
cells. There are real numbers $m,u,v,d$, depending on the fixed bits, such that
\[
  F_P=m,\quad F_{Pe}=m+u\varepsilon,\quad F_{Pg}=m+v\eta,\quad
  F_{Peg}=m+u\varepsilon+v\eta+d\varepsilon\eta.
\]
Thus $D_{eg}=d\varepsilon\eta$. Set $z=m+c$, and define
\[
  A=z+u\varepsilon+v\eta+d\varepsilon\eta,\qquad
  Q=\frac{(z+u\varepsilon)(z+v\eta)}{z}.
\]
Both are positive, with the same row average $z+u\varepsilon$, the same
column average $z+v\eta$, and the same total average $z$. Set
\[
  J_c=\operatorname{Av}\{\phi_c(F_{Peg})-\phi_c(F_{Pe})-\phi_c(F_{Pg})+\phi_c(F_P)\}.
\]
Substituting $\log Q=\log(z+u\varepsilon)+\log(z+v\eta)-\log z$ and using
equality of the row and column averages gives
\[
  \operatorname{Av}(A\log Q)=\operatorname{Av}\{(z+u\varepsilon)\log(z+u\varepsilon)
    +(z+v\eta)\log(z+v\eta)-z\log z\}.
\]
The affine terms in $\phi_c$ cancel, yielding
\begin{equation}\label{eq:4.3}
  J_c=\operatorname{Av}\{A\log(A/Q)-A+Q\}\ge0.
\end{equation}
The last step uses $w\log w-w+1\ge0$. Averaging again over the bits in $P$
gives $\Delta_c(e,g)\ge0$.

If $m\le1$ and $c=1,2$, nonnegativity of the four cells gives $F_{Peg}\le4m$
and $|u|,|v|\le m$. Thus $0<A,Q\le4z\le12$. The second derivative of $w\log w$
on $(0,12]$ is at least $1/12$, so
\[
  J_c\ge\frac{1}{24}\operatorname{Av}(A-Q)^2
     =\frac{1}{24}\left(d-\frac{uv}{m+c}\right)^2.
\]
Write $r_c=d-uv/(m+c)$. Eliminating $uv$ gives
\begin{equation}\label{eq:4.4}
  d=(m+2)r_2-(m+1)r_1,\qquad d^2\le13(r_1^2+r_2^2)\le312(J_1+J_2).
\end{equation}
When $m>1$, the truncated term vanishes, while $J_c$ remains nonnegative.
Averaging over all fixed bits gives \eqref{eq:4.2}.
\end{proof}

\subsection{Summing over All Swaps by a Weighted Potential}\label{sec:4.3}

\begin{lemma}\label{thm:4.3}
Along any swap sequence given by Lemma~\ref{thm:4.1},
\begin{equation}\label{eq:4.5}
  \sum_{i<j}\sum_{r=1}^{N_i}\sum_{s=1}^{N_j}
    \|D_{(i,r),(j,s)}^*\|_2^2
  \le624(n-1)\int_X f\log(1+f)\,\mathrm{d}\mu.
\end{equation}
\end{lemma}

\begin{proof}
Assign weight $w(e)=i-1$ to $e=(i,r)$. For any arrangement $\pi$, write
\begin{equation}\label{eq:4.6}
  V_c(\pi)=\sum_{e\in B}w(e)\left[H_c(P_\pi(e)e)-H_c(P_\pi(e))\right].
\end{equation}
The terms in brackets are nonnegative, and without the weights their sum is
$H_c(B)-H_c(\varnothing)$. Therefore
\begin{equation}\label{eq:4.7}
  0\le V_c(\pi)\le(n-1)[H_c(B)-H_c(\varnothing)].
\end{equation}
Suppose that $e=(i,r)$ and $g=(j,s)$ are swapped, with $i<j$. The two
increments before and after the swap take the following forms:
\[
  \begin{array}{c|cc}
    & \text{increment involving $e$ } & \text{increment involving $g$ }\\ \hline
    \text{before the swap} & H_c(Pe)-H_c(P) & H_c(Peg)-H_c(Pe)\\
    \text{after the swap} & H_c(Peg)-H_c(Pg) & H_c(Pg)-H_c(P)\\
    \text{change} & \Delta_c(e,g) & -\Delta_c(e,g)
  \end{array}
\]
The sets preceding all other bits are unchanged. Hence
\begin{equation}\label{eq:4.8}
  V_c(\pi_{\mathrm{before}})-V_c(\pi_{\mathrm{after}})
    =(j-i)\Delta_c(e,g)\ge\Delta_c(e,g).
\end{equation}
Here the coordinate indices are those in the initial order. Even if the
exponent directions of two monomials are arbitrarily close, $j-i$ is still
at least one.

Summing \eqref{eq:4.8} along the swap sequence and using \eqref{eq:4.7} gives
\begin{equation}\label{eq:4.9}
  \sum_{\text{actual swaps }(e,g)}\Delta_c(e,g)
  \le V_c(\pi_0)-V_c(\pi_M)\le(n-1)\int_X\phi_c(f)\,\mathrm{d}\mu.
\end{equation}
For both $c=1,2$,
\[
  0\le\phi_c(t)=\int_0^t\log(1+u/c)\,\mathrm{d}u\le t\log(1+t).
\]
Summing both sides of \eqref{eq:4.2}, and then using \eqref{eq:4.9} and the
fact that each pair of bits is swapped at most once, gives \eqref{eq:4.5}.
\end{proof}

\paragraph{Placement of the Truncation}
Lemma~\ref{thm:4.2} requires square control only when $F_P\le1$. At all
other positions, nonnegativity in \eqref{eq:4.3} ensures that \eqref{eq:4.8}
still holds. Thus one can first define a fixed function $D_{eg}^*$ for each
pair of bits and then sum all the squares. If the condition that “this is a
swap before the first threshold crossing at some point” were multiplied
directly into the difference, the resulting function might no longer have the
vanishing-average property required in Lemma~\ref{thm:2.3}.

\subsection{Proofs of Theorem~\ref{thm:1.3} and Corollary~\ref{thm:1.4}}\label{sec:4.4}

\subsubsection{Proof of the Finite Model}\label{sec:4.4.1}

\begin{proposition}\label{thm:4.4}
Let $K\subset\prod_i\{0,\ldots,N_i\}$ be nonempty, and suppose that, for
any $k,l\in K$, after deleting the zero entries of $k-l$, its signs change
at most once. Then
\begin{equation}\label{eq:4.10}
  \mu\left\{\max_{k\in K}F_{S(k)}>1\right\}
  \le C_n\int_X\Phi(f)\,\mathrm{d}\mu.
\end{equation}
\end{proposition}

\begin{proof}
Lemma~\ref{thm:4.1} gives the required swaps, and \eqref{eq:4.5} gives
\eqref{eq:2.6} with $\mathcal E=624(n-1)$. Proposition~\ref{thm:2.4}
now proves \eqref{eq:4.10}.
\end{proof}

\subsubsection{From the Finite Model to Arbitrary Translates and Arbitrary Volumes}
\label{sec:4.4.2}

Let $\Gamma$ be the set of all vectors obtained by rounding $\Lambda$ entry
by entry according to \eqref{eq:2.8}. Every rounding function is nondecreasing,
so comparing two vectors can only turn some strict differences into equalities.
After deleting these zero differences, the signs still change at most once.

Fix a product grid and first restrict to the shapes in
$\Gamma\cap[-K,K]^n$ for $K$ large enough that this set is nonempty.
The finite encoding in Section~\ref{sec:2.3} turns each grid cube $Q$ into
the finite product model with $N_i=2K$. Side length $2^{p_i}$ corresponds
to depth $k_i=K-p_i$; the signs of a difference of two depths are merely
reversed simultaneously, so Proposition~\ref{thm:4.4} applies. Applying it
on each $Q$, multiplying back by $|Q|$, and using Jensen's inequality gives
the estimate on this grid. The constant is independent of $K$. Letting
$K\to\infty$ gives the estimate at all scales.

For any product grid $\mathcal D$, let $M_{\mathcal D,\Gamma}$ denote the
dyadic maximal operator whose logarithmic side lengths belong to $\Gamma$.
Lemma~\ref{thm:2.5} yields
\[
  M_\Lambda f\le 6^n\max_{\mathcal D}M_{\mathcal D,\Gamma}f.
\]
There are $2^n$ product grids. Using \eqref{eq:2.9} and the uniform estimate
on every grid gives \eqref{eq:1.4}, completing the proof of
Theorem~\ref{thm:1.3}.

\subsubsection{Geometry of Monomial Families and Optimality of the Logarithmic Exponent}
\label{sec:4.4.3}

\paragraph{Geometric Verification of Corollary~\ref{thm:1.4}}
Omit rows with $a_i+b_i=0$. These rows correspond to sides identically
equal to $1$, whose differences vanish in any comparison. For all remaining
rows, set
\[
  \theta_i=\frac{a_i}{a_i+b_i},\qquad
  u=\log(s/s'),\qquad v=\log(t/t').
\]
Use the same permutation to make the $\theta_i$ nonincreasing, allowing
equality. From
\begin{equation}\label{eq:4.11}
  \frac{\log\ell_i(s,t)-\log\ell_i(s',t')}{a_i+b_i}
    =v+(u-v)\theta_i
\end{equation}
the right-hand side is an affine function of $\theta_i$, so any comparison
of two sets of side lengths satisfies the hypothesis of Theorem~\ref{thm:1.3}.
For \eqref{eq:1.1}, take the coordinate order $1,3,4,2$. Then
\[
  \begin{array}{c|cccc}
    \text{Side length} & s & (st)^{1/2} & (st^2)^{1/3} & t\\
    \hline
    \theta_i & 1 & 1/2 & 1/3 & 0
  \end{array}
\]
Thus the signs are determined successively by $u,(u+v)/2,(u+2v)/3,v$.
No restriction between the parameters $s,t$ has been used here. In particular,
the volume $s^{11/6}t^{13/6}$ can take any positive value.

\paragraph{Optimality of the Logarithmic Exponent}
Let $\Lambda$ be the family in \eqref{eq:1.5} with exponent matrix $A$ of
rank two. Set $a=\sum_i a_i>0$ and $b=\sum_i b_i>0$. On the line segment
$az_1+bz_2=L$ in the first quadrant, choose $N\gtrsim_A L$ equally spaced
points $z^j$ in the direction $w=(b,-a)$, with successive points differing
by $w$, where $L$ is sufficiently large. Let $R_j$ be the rectangle centered
at the origin whose side lengths are $\exp((Az^j)_i)$. Each rectangle
contains the open unit cube $E=(-1/2,1/2)^n$, and $|R_j|=e^L$.

Since $\sum_i(Aw)_i=0$ and $Aw\ne 0$, using
$\min(p,q)=(p+q-|p-q|)/2$ gives
\[
  |R_j\cap R_k|=e^L\exp\left(-\frac12|j-k|\|Aw\|_1\right).
\]
Write $H=\sum_j\ind_{R_j}$. Then $\int H=Ne^L$ and
$\int H^2\lesssim_A Ne^L$, and the Cauchy--Schwarz inequality gives
\[
  \left|\bigcup_j R_j\right|
  \ge\frac{(\int H)^2}{\int H^2}\gtrsim_A Le^L.
\]
On this union, $M_\Lambda\ind_E\ge e^{-L}$. If $\Phi$ in \eqref{eq:1.4}
is replaced by $t(1+\log^+t)^\alpha$, taking $\lambda=e^{-L}/2$ gives
\[
  Le^L\lesssim_{A,\alpha} e^L(1+L)^\alpha,
\]
and hence $\alpha\ge 1$. The four-dimensional model clearly has rank two.
This proves the optimality of the logarithmic exponent $1$ in
Corollary~\ref{thm:1.4} when $\rank A=2$.

\paragraph{The Role of Translation}
The lengths are determined uniformly in advance by \eqref{eq:2.8}, and
translation may affect the grid and the location of the covering cell.
All volume scales are treated in a single finite-model estimate, and no
constants are accumulated layer by layer over volume levels when taking
the limit.

\subsubsection{Differentiation and Scope of Application}
\label{sec:4.4.4}

\begin{corollary}\label{thm:4.5}
Let $\Lambda$ be given by \eqref{eq:1.5} with no zero exponent row.
If $f\in L\log L_{\mathrm{loc}}(\R^n)$, then, for almost every $x\in\R^n$,
\begin{equation}\label{eq:4.12}
  \lim_{\substack{x\in R\in\mathcal R(\Lambda)\\
                   \operatorname{diam} R\to 0}}
  \frac{1}{|R|}\int_R |f(y)-f(x)|\,\mathrm{d}y=0.
\end{equation}
In particular, the four-dimensional Soria rectangle family differentiates
$L\log L_{\mathrm{loc}}(\R^4)$.
\end{corollary}

\begin{proof}
Since $a_i+b_i>0$, setting $s=t\downarrow 0$ makes all side lengths
tend to zero simultaneously. Within any bounded open cube $Q$, it suffices
to study $h=f\ind_{2Q}$, where $2Q$ is its concentric double. Denote
the upper limit on the left-hand side by $O_\Lambda h(x)$. This upper
limit is measurable. Indeed, for every strict upper bound on the diameter,
one can take a countable dense subset in the parameter space of centers
and side lengths. For fixed $x$, containment of $x$ in a rectangle is an
open condition, and the average is continuous in the endpoints, so it
suffices to take the supremum over this countable subfamily.
For any $g\in C_c(\R^n)$, continuity and the triangle inequality give
\[
  O_\Lambda h(x)\le M_\Lambda(h-g)(x)+|h(x)-g(x)|.
\]
For every $\varepsilon>0$, \eqref{eq:1.4} and $\Phi(t)\ge t$ give
\[
  |\{x\in Q:O_\Lambda h(x)>2\varepsilon\}|
  \le (C_n+1)\int_{\R^n}\Phi(|h-g|/\varepsilon)\,\mathrm{d}x.
\]
The right-hand side can be made arbitrarily small. Specifically, first
truncate the large values of $h$. By $\Phi(2t)\le 2(1+\log 2)\Phi(t)$ and
dominated convergence, the modular integral of the truncation error at scale
$\varepsilon/2$ tends to zero. Approximate the bounded truncated function
by smooth convolution, keeping it uniformly bounded, with the $L^1$ error
tending to zero. Since $\Phi(t)\le Ct$ on bounded intervals, the modular
integral of this part also tends to zero. Convexity combines the two errors,
and taking countable sequences $\varepsilon\downarrow 0$ and increasing
$Q$ proves the claim.
\end{proof}

\paragraph{Another Admissible Class of Side Lengths}
Let $c_0=s$ and $c_j=\psi_j(c_{j-1},t)$, where each $\psi_j$ is positive
and nondecreasing in each of its two variables. Then $(s,c_1,\dots,c_m,t)$
also satisfies Theorem~\ref{thm:1.3}. Indeed, compare two sets of
parameters and suppose that $t\ge t'$. Once $c_j\ge c'_j$, every
subsequent term is also no smaller than its counterpart, so the signs
can change at most once from negative to positive. This property also
appears in Lemma~6.6 of Martikainen~\cite{Martikainen2026}. If one only knows that each
side length is separately nondecreasing in $s,t$, this conclusion cannot
be drawn directly.

\paragraph{Relation to Existing Counts}
The optimality in Section~6.E of Martikainen~\cite{Martikainen2026} concerns the
number of incomparable labels. Equation \eqref{eq:4.5} estimates the sum
of squares of mixed differences. Each pair of bits is swapped only once,
and the total energy is controlled by \eqref{eq:4.8}, so no improvement
of that label count is needed here. Throughout the paper, the measure is
either Lebesgue measure or equal-weight measure on a finite product;
general weighted versions are not addressed.

\subsubsection{Common Weights for Arbitrary Finite Rectangle Families}
\label{sec:4.4.5}

Under the hypotheses of Theorem~\ref{thm:1.3}, take any nonempty
finite family $R_1,\dots,R_N\in\mathcal R(\Lambda)$. Set
\[
  U=\bigcup_{j=1}^N R_j,\qquad
  \,\mathrm{d}m=\frac{\,\mathrm{d}x}{|U|}\text{ on }U,\qquad
  g_j=\frac{|U|}{|R_j|}\ind_{R_j},\qquad
  \mathcal H=\operatorname{conv}\{g_1,\dots,g_N\}.
\]

\begin{corollary}\label{thm:4.6}
Take the constant $C_n\ge 1$ in \eqref{eq:1.4}, and let $b=1/(4C_n)$.
Every $h$ minimizing $\int_U e^{bh}\,\mathrm{d}m$ over $\mathcal H$ satisfies
\begin{equation}\label{eq:4.13}
  \int_U e^{bh}\,\mathrm{d}m\le\frac32,\qquad
  \|h\|_{L^q(m)}\le (3/2)^{1/q}\frac{q}{eb}\qquad(1\le q<\infty).
\end{equation}
In particular, writing $h=\sum_j w_j\ind_{R_j}$, we have $w_j\ge 0$ and
$\sum_j w_j|R_j|=|U|$, and the same weights work for every $q$. The
rectangles need not have a common point, and there is no restriction on
their volume ratios.
\end{corollary}

\begin{proof}
The coefficient simplex is compact, and the integral is continuous in the
coefficients, so the minimum is attained. Set
\[
  A=\int_U h e^{bh}\,\mathrm{d}m.
\]
Since $\int_U h\,\mathrm{d}m=1$, we have $A\ge 1$. Taking the right derivative
along $(1-t)h+tg_j$ at $t=0$ gives
\[
  \frac{1}{|R_j|}\int_{R_j}e^{bh}\,\mathrm{d}x
    =\int_U g_je^{bh}\,\mathrm{d}m\ge A\qquad(1\le j\le N).
\]
Let $F=e^{bh}$ on $U$ and zero elsewhere. Then $M_\Lambda F\ge A$ on $U$.
Apply \eqref{eq:1.4} with $0<\lambda<A$, divide by $|U|$, and let
$\lambda\uparrow A$. Since $F$ is bounded and $A\ge 1$, we obtain
\[
  A\le C_n A\int_U\Phi(F/A)\,\mathrm{d}m
   \le C_n\left(\int_U e^{bh}\,\mathrm{d}m+bA\right)\le C_n(1+2bA).
\]
The last step uses $e^y\le 1+ye^y$ for $y\ge 0$. Since $2bC_n=1/2$,
it follows that $A\le 2C_n$, and hence
\[
  \int_U e^{bh}\,\mathrm{d}m\le 1+bA\le 3/2.
\]
The moment estimate follows from $t^qe^{-bt}\le (q/(eb))^q$.
\end{proof}

\paragraph{The Reverse Deduction}
Suppose that every nonempty finite family has some $h\in\mathcal H$
satisfying the first estimate in \eqref{eq:4.13}, uniformly with
$0<b\le 1$. Take finitely many rectangles on which the average of $|f|$
is greater than $\lambda$. Set $v=|f|/\lambda$, so that
$\int_U vh\,\mathrm{d}m>1$. Applying Young's inequality to
\[
  P(t)=(1+t)\log(1+t)-t,\qquad Q(s)=e^s-s-1
\]
gives
\[
  2<\int_U(2v/b)(bh)\,\mathrm{d}m
    \le\int_U P(2v/b)\,\mathrm{d}m+1.
\]
From $P\le\Phi$ and
\[
  \Phi(2t/b)\le (2/b)(1+\log(2/b))\Phi(t)
\]
we obtain $|U|\lesssim_b \int_{\R^n}\Phi(v)\,\mathrm{d}x$.
The superlevel set is the union of these open rectangles, and taking
finite subcovers of arbitrary compact subsets gives \eqref{eq:1.4}.

\section{Multiparameter Soria-type Conjecture}\label{sec:5}

Let
\[
  A=(a_i^j)\in(0,\infty)^{n\times k},\qquad
  a_i^j>0\quad\text{for all }i,j,\qquad \rank A=k.
\]
For $t=(t_1,\ldots,t_k)\in(0,\infty)^k$, define
\[
  \ell_i(t)=\prod_{j=1}^k t_j^{a_i^j}\qquad (1\le i\le n),\qquad
  Q(t)=\prod_{i=1}^n(0,\ell_i(t)).
\]
The rectangle family $\mathcal{R}_A$ consists of all translates of the
rectangles $Q(t)$. Its non-centered maximal operator is
\[
  M_A f(x)=\sup_{\substack{R\in\mathcal{R}_A\\ x\in R}}
  \frac{1}{|R|}\int_R |f(y)|\,\mathrm{d}y.
\]
Strict positivity implies that every coordinate of $p=A(1,\ldots,1)^{\mathsf{T}}$
is positive. Thus $V=A\R^k$ contains a direction that is positive in every
coordinate. Let $m$ be the number of distinct rays determined by the rows
of $A$ up to positive scalar multiples. Then $k\le m\le n$.

\begin{conjecture}\label{thm:5.1}
For every strictly positive exponent matrix $A$ with $\rank A=k$, there is
a constant $C_A$ such that
\begin{equation}\label{eq:5.1}
  |\{M_A f>\lambda\}|
  \le C_A\int_{\R^n}\frac{|f|}{\lambda}
    \left(1+\log^+\frac{|f|}{\lambda}\right)^{k-1}\,\mathrm{d}x
\end{equation}
for every measurable function $f$ and every $\lambda>0$. In other words,
$M_A$ is of weak type $L(\log L)^{k-1}$.
\end{conjecture}

When $k=1$, the work of Chen and Zhang~\cite{ChenZhang2008} shows that the conjecture
is true. When $k=2$, Corollary~\ref{thm:1.4} tells us that the conjecture
is also true. When $k\ge 3$, the conjecture remains open.

For $\gamma,\beta\ge 0$, we use the Young function with two logarithmic factors
\[
  \Phi_{\gamma,\beta}(u)
  =u(1+\log^+u)^\gamma\bigl(1+\log(1+\log^+u)\bigr)^\beta,
  \qquad \log^+u=\max\{\log u,0\}.
\]
The base of the logarithm affects only constants; base two is convenient
in the finite dyadic model. We have

\begin{theorem}\label{thm:5.2}
Under the same assumptions, there exist a positive number $c_n$, depending
only on $n$, and constants, depending only on $A$, such that
\begin{equation}\label{eq:5.2}
  |\{M_A f>\lambda\}|
  \lesssim_A \int_{\{|f|\ge c_n\lambda\}}
    \Phi_{k-1,m-k}\!\left(\frac{|f|}{\lambda}\right)\,\mathrm{d}x
\end{equation}
for every measurable function $f$ and every $\lambda>0$. The estimate is
uniform over arbitrary translations, all volume scales, and representations
of the input.
\end{theorem}

Theorem~\ref{thm:5.2} does not prove Conjecture~\ref{thm:5.1}: in addition
to the principal logarithmic factor, it contains the extra iterated-logarithmic
factor $(1+\log(1+\log^+u))^{m-k}$. The proof outlined below establishes
this theorem and identifies where the additional factor enters.

\paragraph*{Method of proof}
The proof starts from a finite dyadic model and combines two bit-revelation
orders. It then uses label projection, reference-atom truncation, and a
common stopping likelihood product. Sparse selection, a near--far pair
decomposition, and weighted Cauchy--Schwarz provide the principal
square-function and overlap controls. Amplitude dyadic summation and
transfer to continuous translations yield the weak estimate. Finally,
merging positively proportional rows improves the exponent of the additional
iterated-logarithmic factor from $n-k$ to $m-k$.

\paragraph*{Declaration of AI use}
During the preparation of this manuscript, the authors used ChatGPT to
assist with mathematical computations, checking of parts of the proofs, and
language editing. The authors take full responsibility for the mathematical
arguments and the final content of the manuscript.

\paragraph*{Acknowledgments}
J. Chen and D. Fan are partially supported by the National Key R\&D Program
of China under Grant No. 2022YFA1005703. Additional support is provided by
the National Natural Science Foundation of China under Grant No. 12571109
(J. Chen, D. Fan and J. Zhao) and Grant No. 12371105 (D. Fan).

\bigskip
\noindent\begin{minipage}[t]{\linewidth}
\setlength{\parskip}{.25em}
\noindent
Fengyou Sun, School of Computer Science and Technology, Zhejiang Normal
University, Jinhua 321004, China\\
Email address: \href{mailto:fengyou.sun@zjnu.edu.cn}{\texttt{fengyou.sun@zjnu.edu.cn}}.

\medskip
\noindent
Dashan Fan, Department of Mathematical Sciences, University of
Wisconsin--Milwaukee, Milwaukee, WI 53211, USA.\\
Email address: \href{mailto:fan@uwm.edu}{\texttt{fan@uwm.edu}}.

\medskip
\noindent
Junyan Zhao, School of Mathematical Sciences, Zhejiang Normal University,
Jinhua 321004, China\\
Email address: \href{mailto:jyzhaomath@zjnu.edu.cn}{\texttt{jyzhaomath@zjnu.edu.cn}}.

\medskip
\noindent
Jiecheng Chen, School of Mathematical Sciences, Zhejiang Normal University,
Jinhua 321004, China\\
Email address: \href{mailto:jcchen@zjnu.edu.cn}{\texttt{jcchen@zjnu.edu.cn}}.
\par
\end{minipage}\par

\end{document}